\documentclass[12pt, a4paper]{article}
\usepackage[utf8]{inputenc}

\usepackage{graphicx}
\usepackage{lscape}
\usepackage{amsfonts}
\usepackage{amssymb,amsthm,amsmath,color,mathrsfs}
\usepackage[T1]{fontenc}
\usepackage{lmodern}
\usepackage{hyperref}
\usepackage{tikz-cd}
\usepackage{mathtools}

\usepackage{amsmath,amssymb}

\newtheorem{Th}{Theorem}[section]
\newtheorem{Cor}[Th]{Corollary}
\newtheorem{Lem}[Th]{Lemma}
\newtheorem{Prop}[Th]{Proposition}
\newtheorem{Res}[Th]{Result}

\theoremstyle{definition}
\newtheorem{Def}[Th]{Definition}
\newtheorem{Not}[Th]{Note}
\newtheorem{Rem}[Th]{Remark}
\newtheorem{Ex}[Th]{Example}

\theoremstyle{plain}

\let\ta\tau % save the original form of '\tau'
\renewcommand{\ta}{\scalebox{1.44}{$\tau$}}

\newcommand{\R}{\mathbb R}
\newcommand{\N}{\mathbb N}

\newcommand{\K}{\mathbb K}

\newcommand{\mM}{\mathfrak M}
\newcommand{\mX}{\mathfrak X}

\newcommand{\X}{\mathcal X}

\newcommand{\com}[2]{\mathscr C_{#2}(#1)}

\title{Comparability of some non-negative measurable functions using Exponential Vector Space}

\author{Dhruba Prakash Biswas\footnote{BSH Department, Viswam Engineering College, Madanapalle, Andhra Pradesh, 517325, INDIA, e-mail : dhrubaprakash28@gmail.com} and Sandip Jana\footnote{Department of Pure Mathematics, University of Calcutta, 35, Ballygunge Circular Road, Kolkata-700019, INDIA, e-mail : sjpm@caluniv.ac.in} } 

\date{}

\begin{document}
	\maketitle
		\begin{abstract}  An exponential vector space (in short `evs') is an algebraic ordered extension of vector space which consists of a semigroup, scalar multiplication and a compatible partial order structure (see article \cite{C(X)} and article \cite{evs}). The partial order structure brings some hyperspace characteristics on an evs. 
		In this paper, we shall show that the collection of all non-negative $L^{p}$ functions, for $1\leq p\leq\infty$, on a measure space $(\mathfrak{X},\mathfrak{M},\mu)$, where $\mu$ is a positive measure, forms an exponential vector space. We shall compare two functions in these spaces using the concept of comparing functions.		
		The notion of comparing function was developed in article \cite{bal}. Comparing functions measure the degree of comparability between any two elements on a zero-primitive topological evs under certain conditions, which is another aspect of hyperspace attribute on evs. In this paper we shall introduce  a concept of orthogonality between two functions in these spaces and discuss its various aspects.
 \end{abstract}
	
	AMS Classification : 46A99, 28A25, 06F99
	
	Key words : Exponential vector space, topological exponential vector space, non-negative $L^{p}$ functions, non-negative $L^{\infty}$ functions, comparing function, orthogonality, orthogonal complement.
	
\section{Introduction}
			
The study of complex valued $L^{p}$ functions, for $1\leq p\leq\infty$ on any measure space $(\mathfrak{X},\mathfrak{M},\mu)$ where $\mu$ is a positive measure, is an integral part of the literature of Measure Theory and Functional Analysis. Moreover, $L^{p}(\mu)$ becomes a Banach space for $1\leq p\leq\infty$.
	
	Let us first look at the definition of integration of a complex valued integrable function $f$ on $\mathfrak{X}$. If $f=u+iv$, where $u$ and $v$ are real valued measurable functions on $\mathfrak{X}$, then the integration of $f$ is defined as follows:
	
	\vspace{0.2cm}
	\centerline{$\displaystyle\int_{E} f d\mu:=\int_{E}u^{+}d\mu-\int_{E}u^{-}d\mu+i\int_{E}v^{+}d\mu-i\int_{E}v^{-} d\mu,\forall\,E\in\mathfrak{M}$\hspace{0.3cm}--------($*$)} 
	
	\vspace{0.2cm}
	where $u = u^{+} - u^{-}$ and $v = v^{+} - v^{-}$. For any real valued function $h$, $h^{+} := \max\{h,0\}$ and $h^{-} := - \min\{h,0\}$.
	
	In definition $(*)$, one can easily notice that the integration of $f$ is solely dependent on the Lebesgue integration of non-negative measurable functions.
	
	Now for any $g\in L^{p}(\mu)$ for $1\leq p<\infty$, one can observe that $g^{p}\in L^{1}(\mu)$. Again, using definition ($*$), it is possible to break down the integration of $g^{p}$ into four parts, which is nothing but combination of addition, subtraction and scalar multiplication of integrated values of some non-negative measurable functions.
	
	So, the Lebesgue integration theory for complex valued $p$-integrable functions is primarily dependent on the study of non-negative $p$-integrable functions and we denote such collection as $L^{p}_{+}(\mu)$, where $1\leq p<\infty$. Since this space lacks vector space structure, the investigaion of such spaces cannot follow the conventional approach of Functional Analysis. 	To study this space, the theory of \textit{exponential vector space} (in short $``$\textit{evs}'') becomes relevant.
	
 Exponential vector space was first introduced in the article \cite{C(X)} by Prof. S. Ganguly, S. Mitra and S. Jana with the name $``$\textit{quasi vector space}''. In this paper, the algebraic properties of hyperspace $\com{\X}{}$ were investigated and finally those were axiomatised with an additional partial order on $\com{\X}{}$, where $\X$ is a Hausdorff topological vector space over the field $\K$ of real or complex numbers and the set-inclusion operation played the role of partial order. This newly formed ordered algebraic structure was termed as ``\textit{qusi-vector space}'' or in short ``\textit{qvs}''. Later the term ``\textit{exponential vector space}'' was given due to the behaviour of elements in this space in the article \cite{evs}.
	
	Let us start with the definition of exponential vector space.

	\begin{Def}\cite{evs}
		Let $(X,\leq)$ be a partially ordered set, `$+$' be a binary operation on 
		$X$ [called \emph{addition}] and `$\cdot$'$:K\times X\longrightarrow X$ be another composition [called \emph{scalar multiplication}, $K$ being a field]. If the operations and the partial order satisfy the following axioms then $(X,+,\cdot,\leq)$ is called an \emph{exponential vector space} (in short \emph{evs}) over $K$.
		
		$A_1:$ $(X,+)$ is a commutative semigroup with identity $\theta$.

		$A_2:$ $x\leq y\, (x,y\in X)\Rightarrow x+z\leq y+z  \text{ and } \alpha\cdot 
		x\leq
		\alpha\cdot y, \forall\, z\in X,  \forall\, \alpha\in K$

		$A_3:$ (i) $\alpha\cdot(x+y)=\alpha\cdot x+\alpha\cdot y$

		\hspace*{0.80cm}(ii)  $\alpha\cdot(\beta\cdot x)=(\alpha\beta)\cdot x$

		\hspace*{0.80cm}(iii) $(\alpha+\beta)\cdot x \leq \alpha\cdot x+\beta \cdot x$

		\hspace*{0.80cm}(iv) $1\cdot x=x,\text{ where `1' is the multiplicative identity in }K$,

		\hspace*{0.30cm} $\forall\,x,y\in X,\  \forall\,\alpha,\beta\in K$

		$A_4:$ $\alpha\cdot x=\theta \text{ iff }\alpha=0\text{ or }x=\theta$

		$A_5:$ $x+(-1)\cdot x=\theta\text{ iff } x\in X_0:=\big\{z\in X:\ y\not\leq z, \forall\,y \in X\smallsetminus\{z\}\big \}$

		$A_6:$ For each $x \in X, \exists\,p\in X_0\text{ such that }p\leq x$. \label{d:evs}
	\end{Def}
	
	In the above definition, $X_0$ is precisely the set of all minimal elements of the evs $X$ with respect to the partial order on $X$ and it forms the maximum vector space (within $X$) over the same field as that of $X$ (\cite{C(X)}). This vector space $X_0$ is called the `\emph{primitive space}' or `\emph{zero space}' of $X$ and the elements of $X_0$ are called the `\emph{primitive elements}' [\cite{evs}]. 
	
	Thus every evs contains a vector space and conversely, given any vector space $V$, an evs $X$ can be constructed such that $V$ is isomorphic to $X_0$ \cite{evs}. In this sense,``exponential vector space'' can be considered as an algebraic ordered extension of vector space. The axiom $ A_3 $(iii) expresses very rapid growth of the non-primitive elements, since $x\leq \frac {1}{2} x +\frac{1}{2}x$, $\forall x \not \in \thinspace X_0$; whereas axiom $ A_6 $ demonstrates `\textit{positivity}' of all elements with respect to primitive elements. This justifies the nomenclature `exponential vector space'.
	
	\begin{Def}{\cite{Nach}}
		Let `$\leq$' be a preorder in a topological space $Z$; the preorder is said to be \textit{closed} if its graph $G_{\leq}(Z):=\{(x,y)\in Z\times Z: x\leq y\}$ is closed in $Z\times Z$ (endowed with the product topology).
	\end{Def}
	
	\begin{Th}{\em{\cite{Nach}}}
		A partial order `$\leq$' in a topological space $Z$ will be a closed order iff for any $x,y\in Z$ with $x\not\leq y$, $\exists$ open neighbourhoods $U,V$ of $x,y$ respectively in $Z$ such that $(\uparrow U)\cap(\downarrow V)=\emptyset$, where $\uparrow U:=\{x\in Z: x\geq u\text{ for some u }\in U\}$ and $\downarrow V:=\{x\in Z: x\leq v\text{ for some }v\in V\}$.\label{t:partcl}
	\end{Th}
	
	\begin{Def}\cite{evs}
		An exponential vector space $X$ over the field $\K$ of real or complex numbers is said to be a \textit{topological exponential vector space} if there exists a topology on $X$ with respect to which the addition, scalar multiplication are continuous and the partial order `$\leq$' becomes closed (Here $\K$ is equipped with the usual topology).
	\end{Def}
	\begin{Rem}
		If $X$ is a topological exponential vector space then its primitive space $X_0$ becomes a topological vector space, since restriction of a continuous function is continuous. Moreover, the closedness of the partial order `$\leq$' in a topological exponential vector space $X$ readily implies (in view of Theorem \ref{t:partcl}) that $X$ is Hausdorff and hence $X_0$ becomes a Hausdorff topological vector space.\label{rm:topvec}
	\end{Rem}

	\begin{Ex} \cite{mor}
		Let $X:=$ [$0,\infty$)$\times V$, where $V$ is a vector space over the field $\mathbb K$ of real or complex numbers. Define operations and partial order on $X$ as follows :
		for $(r,a),(s,b) \in X $ and $\alpha \in \mathbb K $,\\
		(i) $(r,a)+(s,b) := (r+s,a+b)$\\
		(ii) $\alpha (r,a) := (\lvert\alpha\rvert
		r,\alpha a)$\\
		(iii) $(r,a)\leq (s,b)$ iff $r\leq s$ and $a = b$\\
		Then [$0,\infty$)$\times V$ becomes an exponential vector space with the primitive space \{$0$\}$\times V$ which is clearly isomorphic to $V$.
		
		In this example, if we consider $V$ as a Hausdorff topological vector space, then [$0,\infty$)$\times V$ becomes a topological exponential vector space with respect to the product topology, where [$0,\infty$) is equipped with the subspace topology inherited from the real line $\mathbb R$.
		
		Instead of $V$, if we take the trivial vector space $ \{\theta\} $ in the above example, then the resulting topological evs is [$0,\infty$)$\times\{ \theta\}$ which can be clearly identified with the half ray [$0,\infty$) of the real line. Thus, [$0,\infty$) forms a topological evs over the field $\mathbb K$.\qed\label{e:vect}
	\end{Ex}
	
	\begin{Ex}{\cite{C(X)}}
		Let $\mathscr{C}(\X)$ denote the topological hyperspace consisting of all non-empty compact subsets of a Hausdorff topological vector space $\X$ over the field $\K$ of real or complex numbers. Define addition, scalar multiplication and partial order on $\mathscr{C}(\X)$ as follows:
		
		(i) For $A,B\in\mathscr{C}(\X)$, $A+B:=$ $\big\{a+b:$ $a\in A$, $b\in B\big\}$
		
		(ii) For $A\in\mathscr{C}(\X)$ and $\alpha\in\K$, $\alpha A:=$ $\big\{\alpha a:$ $a\in A\big\}$
		
		(iii) For $A,B\in\mathscr{C}(\X)$, $A\leq B\iff$ $A\subseteq B$
		
		Then $\mathscr{C}(\X)$ becomes an evs over the field $\K$. The primitive space is given by  $[\mathscr{C}(\X)]_{0}$ $=\big\{\{x\}:$ $x\in \X\big\}$.	Moreover, $\mathscr{C}(\X)$ forms a topological evs with respect to the Vietoris topology \cite{Mi}. An arbitrary basic open set in this topology is of the form $V_0^{+}\cap V_{1}^{-}\cap\ldots\cap V_{m}^{-}$, where  $V_0,V_1,\ldots,V_m$ are open in $\X$ with $V_i\subseteq V_0$ for all $i=1,2,\ldots,m$. Here $ V^+:=\big\{A\in\mathscr{C}(\X):A\subseteq V\big\} $, $ V^-:=\big\{A\in\mathscr{C}(\X):A\cap V\neq\emptyset\big\} $, for any $ V\subseteq\X $.\qed
		\label{ex:vietor}
	\end{Ex}

The study of algebraic properties of the hyperspace $\mathscr{C}(\mathcal{X})$ was the primary motivation to introduce the notion of ``\textit{quasi-vector space}'' (in short ``\textit{qvs}''). Later Priti Sharma and Sandip Jana further studied on this structure in their paper \cite{evs} and they provided this space with a new nomenclature ``\textit{exponential vector space}'' for the definite behaviour of this structure. Apart from $\mathscr{C}(\X)$, a large number of examples of exponential vector space was found in various disciplines of Mathematics where this hyperspace structure is well preserved (see \cite{mor}, \cite{bal}, \cite{JTh}, \cite{PTh}). 
		
	In this paper in section 3, we shall discuss the evs structure on the collection $L^p_+(\mu)$ of all non-negative $p$-integrable functions, for $1\leq p<\infty$ and all non-negative essentially bounded functions $L^{\infty}_+(\mu)$ on a measure space $(\mathfrak{X},\mathfrak{M},\mu)$, where $\mu$ is a positive measure. Then we shall discuss how these class of functions become topological exponential vector space with respect to those operations and partial order being compatible with the subspace topology of $L^{p}$ metric topology. Then we shall show that $L^p_+(\mu)$ for $1 \leq p <\infty$ and $L^{\infty}_+(\mu)$ become complete metric spaces.
	
	 In the last section, we shall study various types of comparison between functions in $L^{p}_+(\mu)$ for $1\leq p\leq\infty$ in view of comparing functions. The notion of $`$\textit{comparing function'} on evs was developed in article \cite{bal}. This function helps one to measure the degree of comparability between two non-primitive elements on the evs, which is another aspect of hyperspace characteristics present in the collection $L^{p}_+(\mu)$, $1\leq p\leq\infty$. We shall compute definite mathematical formulae for comparing functions on $L^{p}_+(\mu)$ for $1\leq p\leq\infty$ (Theorems \ref{t:Lp+comparing} and  \ref{t:L+infty}). Then using these comparing functions we shall compare two functions in $L^{p}_+(\mu)$ for $1\leq p\leq\infty$. Meanwhile we shall introduce a concept of orthogonality between two functions in $L^{p}_+(\mu)$ for $1\leq p\leq\infty$. Also we shall introduce the concept of orthogonal complement of a subset of $L^{p}_+(\mu)$ and show that this orthogonal complement forms a subevs (see Definition \ref{d:subevs}) of $L^{p}_+(\mu)$. We shall split $L^{p}_+(\mu)$ as direct summonds using this orthogonal complement of some subevs of $L^{p}_+(\mu)$ (Theorem \ref{t:oplus}).

\section{Prerequisites}
		
\begin{Def} \cite{spri} A subset $Y$ of an exponential vector space $X$ is said to be a \emph{sub exponential vector space} 
	(\emph{subevs} in short) if $Y$ itself is an exponential vector space with respect to the compositions of 
	$X$ being restricted to $Y$.
	\label{d:subevs}\end{Def} 

\begin{Not} \cite{spri} A subset $Y$ of an exponential vector space $X$ over a field $K$ is a sub exponential vector space iff $Y$ satisfies the following :\\ 
	(i) $\alpha x+y\in Y,\ \forall\,\alpha\in K$, $\forall\,x,y \in Y$.\\ 
	(ii) $Y_{0}\subseteq X_{0}\bigcap Y$, where $Y_0:=\big\{z\in Y:y\nleq z,\forall\,y\in Y\smallsetminus\{z\}\big\}$\\ 
	(iii) For any $y\in Y$, $\exists\,p\in Y_{0}$ such that $p\leq y$. 
	
	If $Y$ is a subevs of $X$ then actually $Y_0=X_0\cap Y$, since for any $Y\subseteq X$
	we have $X_0\cap Y\subseteq Y_0$. 
	\label{n:subevs}\end{Not} 
	
	\begin{Def}\cite{mor}
		A map $\phi:X\to Y$ ($X,Y$ being two exponential vector spaces over the field $K$) is called an \textit{order-morphism} if
		
		(i) $f(x+y)=f(x)+f(y)$, $\forall\, x,y\in X$
		
		(ii) $f(\alpha x)=\alpha f(x)$, $\forall\alpha\in K$, $\forall\, x\in X$
		
		(iii) $x\leq y\ (x,y\in X)$ $\implies f(x)\leq f(y)$
		
		(iv) $p\leq q\ \big(p,q\in f(X)\big)$ $\implies f^{-1}(p)\subseteq\downarrow f^{-1}(q)$ and $f^{-1}(q)\subseteq\uparrow f^{-1}(p)$.
		
		Further, if $f$ is bijective (injective, surjective) order-morphism, then it is called \textit{order-isomorphism} (\textit{order-monomorphism}, \textit{order-epimorphism} respectively).
		
		If $X$ and $Y$ both are topological evs over the field $\K$, then the order-isomorphism $f:X\to Y$ is called \textit{topological order-isomorphism} if $f$ is a homeomorphism.
		\label{d:mor}\end{Def}
	
	\begin{Def} \cite{evs} A property of an evs is called an \emph{evs property} if it remains invariant under order-isomorphism.
	\end{Def}
	
	\begin{Prop}{\em\cite{evs}}
		If $f;X\longrightarrow Y$ ($X,Y$ being two exponential vector spaces over the same field $K$) is an order-morphism then $f(M):=\{f(m):m\in M\}$ is a subevs of $Y$ for any subevs $M$ of $X$.\label{p:rangesubevs}
	\end{Prop}
	\begin{Def}\cite{spri} In an evs $X$, the \textit{primitive of any $x\in X$} is defined as the set\\ \centerline{$P_x:=\{p\in X_0 : p\leq x\}$.} The axiom $A_6$ of the Definition \ref{d:evs} ensures that the primitive of each element of an evs is a nonempty set. Also, for any $x\in X$ and any scalar $\alpha$, $\alpha P_x=P_{\alpha x}$.
		\label{d:primitive}\end{Def}

	\begin{Def}\cite{spri} An evs $X$ is said to be a \emph{single primitive evs} if $P_x$ is a singleton set for each $x\in X.$ Also, in a single primitive evs $X$, $P_{x+y}=P_x+P_y$, $\forall\,x, y\in X$.
		
		Single primitivity is an evs property \cite{spri}.
		\label{d:sp}\end{Def}
	
	\begin{Def}
		An evs $X$ is said to be a \emph{zero primitive evs} if $P_x=\{\theta\}, \forall x\in X$.
		
		Clearly an evs $X$ is zero primitive iff $X_0=\{\theta\}$. Also zero primitivity is an evs property.\label{d:zp}
		\end{Def}
	
	\begin{Def} \cite{JTh}
		An evs $X$ is said to be an \emph{additive primitive evs} if $P_{x+y}=P_x+P_y$,  $\forall x, y\in X.$ 
		
		Additive primitivity is an evs property \cite{JTh}.
		\label{d:ap}\end{Def}
	
	\begin{Def} \cite{bal}
		An element $x$ in an evs $X$ over $\K$ is said to be a \emph{balanced element} if $\alpha x\leq x, \forall \alpha\in \K$ with $|\alpha|\leq 1$.
		
		An evs $X$ over $\K$ is said to be a \emph{balanced evs} if each element of $X$ is a balanced element.	
		
		The property of an evs to be balanced is an evs property \cite{bal}.	
		\label{d:balanced}\end{Def}
	
	\begin{Def} \cite{JTh}
		An element $x$ in an evs $X$ over $\K$ is said to be a \emph{homogeneous element} if $\alpha x=|\alpha| x, \forall \alpha\in \K$. 
		
		An evs $X$ over $\K$ is said to be \emph{homogeneous} if each element of $X$ is a homogeneous element. A balanced evs is always homogeneous but not conversely.
		
		The property of an evs to be homogeneous is an evs property.
		\label{d:homo}\end{Def}
	
	\begin{Def} \cite{JTh}
		An element $x$ in an evs $X$ over $\K$ is said to be a \emph{convex element}\index{Convex element of an evs} if $(\alpha+\beta)x=\alpha x+\beta x, \forall \alpha, \beta \in\K$ with $\alpha, \beta \geq 0$.
		
		An evs $X$ over $\K$ is said to be \emph{convex}\index{Convex evs} if each element of $X$ is a convex element.
		
		The property of an evs to be convex is an evs property.
		\label{d:convex}\end{Def}

\section{Evs structure on some non-negative measurable functions}

		In this section, we shall discuss how to bring the evs structure on the collection of non-negative measurable functions. We have considered mainly the $ p $-integrable functions and essentially bounded functions. Our endeavour results in a positive impact. We are able to introduce topological evs structure on these collections.  
		
		Let $1\leq p< \infty$ and $(\mX,\mM,\mu)$ be a measure space, $\mu$ being a positive measure. We define\\ \centerline{$L^{p}_{+}(\mu):=\big\{f\in L^{p}(\mu):f(x)\geq 0,\forall\,x\in\mX\big\}$ and}\index{$L^p_{+}(\mu)$}\\
		\centerline{$L^{\infty}_{+}(\mu):=\big\{f\in L^{\infty}(\mu):f(x)\geq 0,\forall\,x\in\mX\big\}$}
		
\noindent [We sometimes may use the notation $L^p_+(\mathfrak{X}),\ 1\leq p\leq\infty$ instead of $L^{p}_{+}(\mu)$, whenever necassary.]
		
		In these collections as usual we write `$ f=g $' to mean $ f(x)=g(x) $ for almost all $ x\in\mX $ i.e. $ \mu\{x\in\mX:f(x)\neq g(x)\}=0 $. We sometimes write this fact as ``$ f=g $ $\mu$-almost everywhere''. Since elements of the Banach space $L^p(\mu)$ are actually equivalence classes, it may so happen that for an $f\in L^p(\mu)$, $f(x)\geq0\ \mu$-almost everywhere on $\mathfrak{X}$. Then we can redefine $f(x)$ on the set $\{x\in\mathfrak{X}:f(x)<0\}$ with $\mu$-measure 0 in such a way that $f(x)\geq0$ for all $x\in\mathfrak{X}$. Thus definition of $L^p_+(\mu)$ for $1\leq p\leq\infty$ is plausible.
		
		We define addition, scalar multiplication and partial order on $L^{p}_{+}(\mu)$ as follows:
		
		For $f,g\in L^{p}_{+}(\mu)$ and $\alpha\in\K$, where $\K$ is the field of real or complex numbers,

		(i) $(f+g)(x):=f(x)+g(x)$ for all $x\in\mX$.
		
		(ii) $(\alpha\cdot f)(x):=|\alpha|f(x)$ for all $x\in \mX$.
		
		(iii) $f\leq g\iff f(x)\leq g(x)$ for almost all $x\in\mathfrak{X}$.
		
		It is a routine work to verify that $`\leq$' is a partial order on $L^{p}_{+}(\mu)$.

		Now we shall prove that \big($L^{p}_{+}(\mu),+,\cdot,\leq$\big) forms an evs over the field $\K$ of real or complex numbers.
		
		\textbf{A1 :} Clearly, \big($L^{p}_{+}(\mu),+$\big) is a commutative semigroup with identity $\theta$, where $ \theta(x):=0 $ for all $ x\in\mX $.
		
		\textbf{A2 :} Let $f,g\in L^{p}_{+}(\mu)$ such that $f\leq g$. Then $f(x)\leq g(x)$ for almost all $x\in\mX$. So, for any $h\in L^{p}_{+}(\mu)$, we can write $f(x) + h(x)$ $\leq$ $g(x) + h(x)$ for almost all $x\in\mX$. This implies $f + h\leq g + h$, for all $h\in L^{p}_{+}(\mu)$.
		
		Let $\alpha\in\K$. Then $(\alpha f)(x)$ $=|\alpha| f(x)\leq |\alpha| g(x)$ $=(\alpha g)(x)$ for almost all $x\in \mX$. Hence $\alpha f\leq \alpha g$, for all $\alpha\in\K$.
		
		\textbf{A3 (i) :} Let $f,g\in L^{p}_{+}(\mu)$ and $\alpha\in\K$. $(\alpha(f+g))(x)$ $=|\alpha| (f+g)(x)$ $=|\alpha|(f(x) + g(x))$ $=|\alpha| f(x)$ $+$ $|\alpha| g(x)$ $=(\alpha f)(x)$ $+$ $(\alpha g)(x)$ $=(\alpha f + \alpha g)(x)$ for all $x\in\mX$. Hence $\alpha(f+g)$ $=\alpha f$ $+$ $\alpha g$ for all $\alpha\in\K$ and for all $f,g\in L^{p}_{+}(\mu)$.
		
		\textbf{A3 (ii) :} Let $\alpha,\beta\in\K$ and $f\in L^{p}_{+}(\mu)$. Then $[\alpha(\beta f)](x)$ $=|\alpha|(\beta f)(x)$ $=|\alpha||\beta| f(x)$ $=|\alpha \beta| f(x)$ $=[(\alpha\beta)f](x)$ for all $x\in \mX$. Therefore $\alpha(\beta f)$ $=(\alpha\beta) f$ for all $\alpha,\beta\in\K$ and for all $f\in L^{p}_{+}(\mu)$.
		
		\textbf{A3 (iii) :} Let $f\in L^{p}_{+}(\mu)$ and $\alpha,\beta\in\K$. Then $[(\alpha+\beta)f](x)$ $=|\alpha + \beta| f(x)$ $\leq$ $(|\alpha| + |\beta|)f(x)$ \big(since $f(x)\geq 0$ for all $x\in\mX$\big) $=|\alpha| f(x)$ $+$ $|\beta| f(x)$ $=(\alpha f)(x)$ $+$ $(\beta f)(x)$ $=(\alpha f + \beta f)(x)$ for all $x\in\mX$. Hence $(\alpha + \beta ) f$ $\leq$ $\alpha f$ $+$ $\beta f$ for all $\alpha,\beta\in\K$ and for all $f\in L^{p}_{+}(\mu)$.
		
		\textbf{A3 (iv) :} Obviously $1\cdot f$ $=f$ for all $f\in L^{p}_{+}(\mu)$.
		
		\textbf{A4 :} Let $\alpha\in\K$ and $f\in L^{p}_{+}(\mu)$ such that $\alpha f$ $=\theta$. Then $|\alpha|f(x)= 0$ for almost all $x\in\mX$. If $\alpha\not=0$ then, $f(x)= 0$ for almost all $x\in\mX$. The reverse implications are immediate. Therefore $\alpha f=\theta$ $\iff \alpha = 0$ or $f = \theta$.
		
		\textbf{A5 :} For any $f\in L^{p}_{+}(\mu)$, $f + (-1)\cdot f =\theta$ $\iff$ $f(x) + f(x) = 0$ for almost all $x\in\mX$ $\iff f(x)= 0$ for almost all $x\in\mX$ $\iff f=\theta$. Let $f\in L^{p}_{+}(\mu)\smallsetminus\{\theta\}$. Then $\frac{1}{2}f(x)\leq f(x)$ for all $x\in\mX$ $\implies\frac{1}{2}f\leq f$ and $\frac{1}{2}f \not = f$ (since $f\not = \theta$) $\implies f\not\in [L^{p}_{+}(\mu)]_{0}$. Therefore $[L^{p}_{+}(\mu)]_{0}$ $= \{\theta\}$. Hence $f + (-1)\cdot f =\theta$ $\iff f\in [L^{p}_{+}(\mu)]_{0}$.
		
		\textbf{A6 :} For each $f\in L^{p}_{+}(\mu)$, $f(x)\geq 0$ for all $x\in\mX$ i.e. $f\geq \theta$, where $\theta\in [L^{p}_{+}(\mu)]_{0}$.
		
		Hence \big($L^{p}_{+}(\mu), +, \cdot, \leq$\big) is an evs over the field $\K$ of real or complex numbers.

		\begin{Th}
			$L^{p}_{+}(\mu)$ is a zero primitive (Definition \ref{d:zp}), single primitive (Definition \ref{d:sp}), additive primitive (Definition \ref{d:ap}), balanced (Definition \ref{d:balanced}), homogeneous (Definition \ref{d:homo}) and convex (Definition \ref{d:convex}) evs.
			\label{t:Lp+prop}
		\end{Th}
		
		\begin{proof}
			Since $[L^{p}_{+}(\mu)]_{0}=\{\theta\}$, $L^{p}_{+}(\mu)$ is a zero primitive evs and hence is a single primitive evs and additive primitive evs. Let $\alpha \in\K$ with $|\alpha|\leq 1$. Then for any $f\in L^{p}_{+}(\mu)$, $|\alpha| f(x)\leq f(x)$ for all $x\in\mX$ (because $f(x)\geq 0$ for all $x\in\mX$).  It implies $(\alpha f)(x)\leq f(x)$  for all $x\in\mX$ and so $ \alpha f\leq f$,  for all $\alpha\in\K$ with $|\alpha|\leq 1$. Therefore $L^{p}_{+}(\mu)$ is a balanced evs. Hence it is a homogeneous evs also. Let $\alpha,\beta\in\K$ with $\alpha,\beta\geq 0$. Then for any $f\in L^{p}_{+}(\mu)$, $(\alpha + \beta)f(x)=|\alpha+\beta|f(x)=(|\alpha|+|\beta|)f(x) =|\alpha| f(x) +|\beta| f(x)= (\alpha f)(x) + (\beta f)(x)$ for all $x\in\mX$. Thus $(\alpha + \beta)f = \alpha f + \beta f$. Hence $L^{p}_{+}(\mu)$ is a convex evs.
		\end{proof}
		
		Define a metric $d$ on $L^{p}_{+}(\mu)$ by\\ \centerline{$d(f,g):=$ $\|f-g\|_{p}=\displaystyle\left(\int_\mX|f-g|^pd\mu\right)^{\frac{1}{p}}$ for all $f,g\in L^{p}_{+}(\mu)$}
		We now show below that $L^{p}_{+}(\mu)$ is a topological evs with respect to the topology $\ta(d)$ induced by this metric $ d $.

		\begin{Lem}
			The addition $`+$' $:L^{p}_{+}(\mu)\times L^{p}_{+}(\mu)\to L^{p}_{+}(\mu)$ is continuous.\label{l:Lp+add}	
		\end{Lem}
		\begin{proof}
			Since addition $`+$' $:L^{p}(\mu)\times L^{p}(\mu)\to L^{p}(\mu)$ is continuous in $L^p$-norm topology, it is also continuous on $L^{p}_{+}(\mu)$ in $\ta(d)$ topology because restriction of a continuous map is continuous.
		\end{proof}	
		\begin{Lem}
			Scalar multiplication $`\cdot$'$:\K\times L^{p}_{+}(\mu)\to L^{p}_{+}(\mu)$ is continuous.\label{l:Lp+sca}
		\end{Lem}
		\begin{proof}
			Let $\{f_\lambda\}_{\lambda\in D}$ be a net ($D$ being a directed set) in $L^{p}_{+}(\mu)$ such that $f_\lambda\to f$ in $\ta(d)$ topology and $\{\alpha_\lambda\}_{\lambda\in D}$ be a net in $\K$ such that $\alpha_{\lambda}\to \alpha$ in usual topology. Then $|\alpha_{\lambda}|\to |\alpha|$ in usual topology. So $\|\alpha_\lambda f_\lambda - \alpha f\|_{p}$ $=\|\alpha_{\lambda} f_\lambda - \alpha_{\lambda} f + \alpha_{\lambda} f -\alpha f\|_{p}$ $\leq \|\alpha_{\lambda} f_\lambda - \alpha_{\lambda} f \|_{p} + \| \alpha_{\lambda} f -\alpha f\|_{p}$ $=|\alpha_\lambda|\big\|f_\lambda-f\big\|_{p} + |\alpha_\lambda -\alpha|\|f\|_{p}$ $\to 0$. Hence scalar multiplication is continuous.
		\end{proof}
		\begin{Res}
			Let $f,g\in L^{p}_{+}(\mu)$. Then $f\leq g$ $\iff$ $\|f\|_{p,E}\leq \|g\|_{p,E}$ for all $E\in\mM$, where $\|f\|_{p,E}:=$ $\displaystyle\left(\int_{E} |f|^{p} d\mu\right)^{\frac{1}{p}}$ if $1\leq p <\infty$. \label{r:Lp+rel}
		\end{Res}
		\begin{proof}
			 First, let $f\leq g$. So, it follows $f(x)\leq g(x)$ for almost all $x\in\mX$. Let $E\in\mM$. Then $f(x)\leq g(x)$ for almost all $x\in E$ and thus $ |f(x)|^{p}\leq |g(x)|^{p}$ for almost all $x\in E$. It follows $\displaystyle\int_{E} |f|^p d\mu$ $\leq\displaystyle\int_{E}|g|^{p} d\mu$. Since $E\in\mM$ is arbitrary, $f\leq g \implies \|f\|_{p,E}\leq\|g\|_{p,E}, \forall\, E\in\mM$.  
			
			Conversely, let $\|f\|_{p,E}\leq \|g\|_{p,E}$ for all $E\in\mM$ which implies $\displaystyle\int_{E} |f|^{p}d\mu\leq \int_{E} |g|^{p} d\mu$ for all $E\in\mM$. Define $D:=$ $\big\{x\in\mX:$ $f(x)>g(x)\big\}$ $=\big\{x\in\mX:$ $(f-g)(x)>0\big\}$. Let us define $D_{n}:=\big\{x\in\mX:$ $f(x)-g(x)> \frac{1}{n}\big\}$, for all $n\in\N$. Then $D,D_n\in\mM$ for all $n\in\N$. Also it is easy to observe that $D=\displaystyle\bigcup_{n\in\N} D_n$. If $\mu(D)>0$, then there exists $m\in\N$ such that $\mu(D_m)>0$. Now for all $x\in D_m$, $f(x)> g(x) + \frac{1}{m} \implies |f(x)|^{p}>$ $|g(x)+\frac{1}{m}|^{p}$ $\geq|g(x)|^{p} + \frac{1}{m^{p}}$. Therefore  $\displaystyle\int_{D_m}^{}|f|^{p} d\mu \geq \displaystyle\int_{D_m}|g|^{p} d\mu+\displaystyle\int_{D_m} \tfrac{1}{m^{p}} d\mu=\int_{D_m}|g|^{p} d\mu +\tfrac{1}{m^{p}}\mu(D_m)>\int_{D_m}|g|^{p} d\mu$ \big(since $\mu(D_m)>0$\big). This implies $\|f\|_{p,D_m}> \|g\|_{p,D_m}$, which is a contradiction as $\|f\|_{p,E}\leq \|g\|_{p,E}$ for all $E\in\mM$. Therefore $\mu(D)=0$ and this implies $f(x)\leq g(x)$ for almost all $x\in\mX$ i.e. $f\leq g$.	
		\end{proof}
		\begin{Res}
			Let $A,B\in\mM$ such that $A\subseteq B$. Then $\|f\|_{p,A}\leq\|f\|_{p,B}$.\label{r:Lp+subs}
		\end{Res}
		\begin{proof}
			$\displaystyle\int_{B}^{} |f|^{p} d\mu$ $=\displaystyle\int_{A}^{} |f|^p d\mu$ $+$ $\displaystyle\int_{B\smallsetminus A}^{} |f|^{p} d\mu$ $\geq\displaystyle\int_{A}^{} |f| ^{p} d\mu$ $\implies \|f \|_{p,B}\geq \|f \|_{p,A}$.
		\end{proof}
		\begin{Lem}
			The partial order $`\leq$' is closed.\label{l:Lp+prcl}
		\end{Lem}
		\begin{proof}
			Let $\{f_n\}_{n\in\N}$ and $\{g_n\}_{n\in\N}$ be two sequences in $L^{p}_{+}(\mu)$ such that $f_n$ converges to $f$ and $g_n$ converges to $g$ in metric topology $\ta(d)$ on $L^{p}_{+}(\mu)$ and $f_n\leq g_n$ for all $n\in\N$. Hence by Result \ref{r:Lp+rel}, $\|f_n\|_{p,E}\leq \|g_n\|_{p,E}$ for all $E\in\mM$. Now for any $E\in\mM$, we have $\big|\|f_n\|_{p,E}-\|f\|_{p,E}\big|\leq \|f_n-f\|_{p,E}\leq \|f_n-f\|_{p}$ (by Result \ref{r:Lp+subs}). Since $\|f_n-f\|_{p}\to 0$ as $n\to\infty$, $\big|\|f_n\|_{p,E}-\|f\|_{p,E}\big|\to 0$ as $n\to\infty$ i.e. $\|f_n\|_{p,E}\to \|f\|_{p,E}$ as $n\to \infty$. Similarly $\|g_n\|_{p,E}\to \|g\|_{p,E}$ as $n\to \infty$. It then follows that $\|f\|_{p,E}\leq\|g\|_{p,E}$. Since $E\in\mM$ is arbitrary, by Result \ref{r:Lp+rel}, it follows that $f\leq g$.
			
			Therefore the partial order $`\leq$' is closed.
		\end{proof}
		
		\begin{Th}
			$L^{p}_{+}(\mu)$ is a topological evs.\label{t:Lp+topevs}
		\end{Th}
		
		\begin{proof}
			Since addition and scalar multiplication operations are continuous (by Lemma \ref {l:Lp+add} and Lemma \ref {l:Lp+sca}) and partial order is closed in $\ta(d)$ topology on $L^{p}_{+}(\mu)$ (by Lemma \ref {l:Lp+prcl}), $L^{p}_{+}(\mu)$ is a topological evs.
		\end{proof}
		
		\begin{Th}{\emph{\cite{Di}}}
			Let $\big(X,\mathscr{A},\mu\big)$ be a measure space and let $1\leq p\leq\infty$. Let $f\in L^{p}(\mu)$ and let $f_n\in L^{p}(\mu)$ be a sequence such that $\lim\limits_{n\to\infty}$ $\|f_n-f\|_p = 0$. If $p=\infty$ then $\{f_n\}_n$ converges almost everywhere to $f$. If $p<\infty$ then there exists a subsequence $\{f_{n_i}\}_i$ that converges almost everywhere to $f$. \label{t:conv}
		\end{Th}
		
	\begin{Th}	$L^{p}_{+}(\mu)$ is a complete evs.\label{t:Lp+clo}
	\end{Th}
	\begin{proof} Since $L^{p}(\mu)$ is a Banach space it is enough to prove that
		$L^{p}_{+}(\mu)$ is a closed subset of $L^{p}(\mu)$. For this
		let $\{f_n\}_n$ be a sequence in $L^{p}_{+}(\mu)$ such that $f_n\to f$ in $L^p$-norm. Then there exists a subsequence $\{f_{n_k}\}_{k\in\N}$ such that $f_{n_k}\to f$ pointwise almost everywhere (by Theorem \ref{t:conv}). Define $B:=\big\{x\in\mX:\displaystyle\lim_{k\to\infty}f_{n_k}(x)\not= f(x)\big\}$. Then $B\in\mM$ with $\mu(B)=0$. Thus for all $x\notin B$ we have $f(x)=\displaystyle\lim_{k\to\infty}f_{n_k}(x)\geq 0$. Since $\mu(B)=0$, we can redefine $ f(x) $ on $ B $ so that $ f(x)\geq0 $ for all $ x\in\mX $. Therefore $f\in L^{p}_{+}(\mu)$. Hence $L^{p}_{+}(\mu)$ is a closed subset of $L^{p}(\mu)$.
	\end{proof}
	
	Defining addition, scalar multiplication and partial order on $L^{\infty}_{+}(\mu)$ in a similar manner as previously defined for $L^{p}_{+}(\mu)$, where $1\leq p<\infty$, we can show as above that \big($L^{\infty}_{+}(\mu),+,\cdot,\leq$\big) becomes an evs over the field $\K$ of real or complex numbers. Also we have the following evs properties of $ L^{\infty}_{+}(\mu) $.
	
	\begin{Th}
		$L^{\infty}_{+}(\mu)$ is a zero primitive (Definition \ref{d:zp}), single primitive (Definition \ref{d:sp}), additive primitive (Definition \ref{d:ap}), balanced (Definition \ref{d:balanced}), homogeneous (Definition \ref{d:homo}) and convex (Definition \ref{d:convex}) evs.
	\end{Th}
	\begin{proof}
		Proof of this theorem is similar as that of Theorem \ref{t:Lp+prop}.
	\end{proof}
	
	Define a metric $ d $ on  $L^{\infty}_{+}(\mu)$ by $d(f,g):=\|f-g\|_{\infty}$, for all $f,g\in L^{\infty}_{+}(\mu)$, where $\|f-g\|_{\infty}:=\text{essential supremum of }|f-g|$. Then in a similar manner as in case of $ L^p_+(\mu) $ we can have the following lemmas.
	\begin{Lem}
		The addition $`+$' $:L^{\infty}_{+}(\mu)\times L^{\infty}_{+}(\mu)\to L^{\infty}_{+}(\mu)$ is continuous.	\label{l:Linf+add}
	\end{Lem}
	
	\begin{Lem}
		Scalar multiplication $`\cdot$'$:\K\times L^{\infty}_{+}(\mu)\to L^{\infty}_{+}(\mu)$ is continuous. \label{l:Linf+sca}
	\end{Lem}
	
	To prove that the partial order `$ \leq $' is closed with respect to the metric topology $ \ta(d) $ we need the following result.
	
	\begin{Res}
		Let $f,g\in L^{\infty}_{+}(\mu)$. Then $f\leq g$ $\iff$ $\|f\|_{\infty,E}\leq \|g\|_{\infty,E}$ for all $E\in\mM$, where $\|f\|_{\infty,E}:=\inf\big\{\beta:f(x)\leq \beta\text{ for almost all } x\in E\big\}$. {\em \big[$ \|f\|_{\infty,E} $ is called the \textit{essential supremum} of $ f $ on $ E $\big]}\index{essential supremum} \label{r:Linf+rel}
	\end{Res}
	
	\begin{proof}
		First, we suppose that $f\leq g$. Then $ f(x)\leq g(x) $ for almost all $ x\in\mX $. Let $E\in\mM$. Define $\Lambda:=\big\{\alpha:g(x)\leq \alpha$ $\text{ for almost all }x\in E\big\}$. Fix $\alpha\in\Lambda$. So $ g(x)\leq\alpha $ for almost all $ x\in E $ which implies $ f(x)\leq\alpha$ for almost all $ x\in E $. Thus $\|f\|_{\infty,E}\leq \alpha$. Since $\alpha\in\Lambda$ is arbitrary, $\|f\|_{\infty,E}\leq\inf \Lambda=\|g\|_{\infty,E}$.
		
		Conversely, let $\|f\|_{\infty,E}\leq \|g\|_{\infty,E}$ for all $E\in\mM$. Define $D:=$ $\big\{x\in \mX:$ $f(x)>g(x)\big\}$ and $D_n:=$ $\big\{x\in\mX:$ $f(x)-g(x)>\frac{1}{n}\big\}$, $\forall\, n\in\N$. Since $ f,g $ are measurable functions, $D,D_n\in\mM$ for all $n\in\N$. Clearly $D=\bigcup\limits_{n\in\N} D_n$. We claim that $ \mu(D_n)=0 $ for all $ n\in\N $. If not, let $ \mu(D_j)>0 $ for some $ j\in\N $. Then $ \|f\|_{\infty,D_j}\geq f(x)>g(x)+\frac{1}{j} $ for almost all $ x\in D_j $. This implies $ \|f\|_{\infty,D_j}\geq \|g\|_{\infty,D_j}+\frac{1}{j}>\|g\|_{\infty,D_j} $. This contradicts the hypothesis. Therefore $ \mu(D_n)=0 $ for all $ n\in\N $ and hence $ \mu(D)=0 $. Consequently $ f(x)\leq g(x) $ for almost all $ x\in\mX $ i.e. $ f\leq g $.
	\end{proof}
	
	\begin{Res}
		Let $A,B\in \mM$ such that $A\subseteq B$. Then for any $f\in L^{\infty}_{+}(\mu)$, $\|f\|_{\infty,A}\leq \|f\|_{\infty,B}$.\label{r:Linf+subs}
	\end{Res}
	
	\begin{proof}
		Since $ A\subseteq B $, we can say that if $ f(x)\leq\alpha $ for almost all $ x\in B $ then $ f(x)\leq\alpha $ for almost all $ x\in A $. It then follows that $ \|f\|_{\infty,A}\leq\|f\|_{\infty,B} $.
	\end{proof}
	
	\begin{Lem}
		The partial order $`\leq$' is closed.\label{l:Linf+prcl}
	\end{Lem}
	\begin{proof}
		Let $\{f_n\}_{n\in\N}$ and $\{g_n\}_{n\in\N}$ be two sequences in $L^{\infty}_{+}(\mu)$ such that $f_n$ converges to $f$ and $g_n$ converges to $g$ in $L^{\infty}$-norm and $f_n\leq g_n$ for all $n\in\N$. By Result \ref{r:Linf+rel}, for any $n\in\N$,  $\|f_n\|_{\infty,E}\leq \|g_n\|_{\infty,E}$ for all $E\in\mM$. Fix $E\in\mM$. Then $\big|\|f_n\|_{\infty,E}-\|f\|_{\infty,E}\big|\leq \|f_n-f\|_{\infty,E}\leq \|f_n-f\|_{\infty}$ (by Result \ref{r:Linf+subs}). Since $\|f_n-f\|_{\infty}\to 0$ as $n\to\infty$, $\big|\|f_n\|_{\infty,E}-\|f\|_{\infty,E}\big|\to 0$ as $n\to\infty$ i.e. $\|f_n\|_{\infty,E}\to \|f\|_{\infty,E}$ as $n\to \infty$. Similarly $\|g_n\|_{\infty,E}\to \|g\|_{\infty,E}$ as $n\to \infty$. Thus it follows that $\|f\|_{\infty,E}\leq\|g\|_{\infty,E}$. Since $E\in\mM$ is arbitrary, we can say that $f\leq g$ (by Result \ref{r:Linf+rel}). 
		
		Hence the partial order $`\leq$' is closed.
	\end{proof}
	\begin{Th}
		$L^{\infty}_{+}(\mu)$ is a topological evs.\label{t:Linf+topevs}
	\end{Th}
	
	\begin{proof}
		Since addition and scalar multiplication operations are continuous (by Lemma \ref {l:Linf+add} and Lemma \ref {l:Linf+sca}) and partial order is closed in $\ta(d)$ on $L^{\infty}_{+}(\mu)$ (by Lemma \ref{l:Linf+prcl}), $L^{\infty}_{+}(\mu)$ is a topological evs.
	\end{proof}
	
 \begin{Th}$L^{\infty}_{+}(\mu)$ is a complete evs.
\end{Th}

\begin{proof} 
	Since $L^{\infty}(\mu)$ is a Banach space, it is enough to prove that $L^{\infty}_{+}(\mu)$ is a closed subset of $L^{\infty}(\mu)$.
	For this let $\{f_n\}_{n}$ be a sequence in $L^{\infty}_{+}(\mu)$ such that $f_n\to f$ in metric topology $\ta(d)$ on $L^\infty(\mu)$. It is only required to prove that $f\in L^{\infty}_{+}(\mu)$. By Theorem \ref{t:conv}, it follows that $f_n\to f$ pointwise almost everywhere. Define  $B:=\big\{x\in\mX:\displaystyle\lim_{n\to\infty}f_n(x)\not=f(x)\big\}$. Then $B\in\mM$ and $\mu(B)=0$. Now for any $x\in\mX\smallsetminus B$,  $f(x)=\displaystyle\lim_{n\to\infty}f_n(x)\geq 0$. Since $ \mu(B)=0 $, we can redefine $ f $ on $ B $ so that $ f(x)\geq0 $ for all $ x\in\mX $. Then $f\in L^{\infty}_{+}(\mu)$. Consquently, $L^{\infty}_{+}(\mu)$ is a closed subset of $L^{\infty}(\mu)$.
\end{proof}

\section{Comparability of measurable functions using comparing function}
	
	In an exponential vector space, the partial order acts in producing huge collection of non-comparable elements, which is a display of $`$\textit{exponential}' or $`$\textit{hyperspace}' characteristics on evs. In article \cite{bal}, a notion of \textit{comparing functions} was developed to measure the degree of comparability between any two non-primitive elements on a zero-primitive topological evs. In this section, we shall first compute simple formulae for comparing functions on $L^{p}_{+}(\mu)$ spaces and with the help of such formulation, we shall investigate comparability of some non-negative measurable functions. Meanwhile we shall introduce the concepts of orthogonality between two measurable functions and orthogonal complement of a subset of $L^{p}_{+}(\mu)$ and explore their several aspects.  Let us first discuss comparing function.
	
	\begin{Def}\cite{bal}
			Let $X$ be a zero primitive evs over the field $\K$ of real or complex numbers with additive identity $\theta$. For $x,y\in X$, the \textit{comparing spectrum of $y$ relative to $x$} is defined by $\sigma_{x}(y):=\big\{\lambda\in\K:$ $\lambda x\leq y\big\}$.
		
		Since $X$ is zero primitive, $y\geq\theta,\forall\,y\in X$ and hence $0\in\sigma_x(y)$ so that it is nonempty.
	\end{Def}
	
	\begin{Prop}{\em\cite{bal}}
		For a topological evs $X$, $\sigma_x(y)$ is bounded, $\forall\,x\neq\theta,\forall\,y\in X$.
		\label{p:specbdd}\end{Prop}
	
	\begin{Def}{\cite{bal}}
		Let $X$ be a zero primitive topological evs over the field $\K$ of real or complex numbers. For any $x\,(\neq\theta)\in X$, the \textit{comparing function relative to $x$}, denoted by $C_{x}$, is defined as\\ \centerline{$C_{x}(y):=\underset{\lambda\in\sigma_{x}(y)}{\sup}|\lambda|$, for all $y\in X$.}
		
		By Proposition \ref{p:specbdd}, $C_x$ is well-defined and $C_x(y)\in[0,\infty),\,\forall\,x\neq\theta, \forall\,y\in X$.
	\end{Def}

%		\begin{Res}{\em\cite{bal}}
%		Let $X$ be a zero primitive topological evs over the field $\K$ of real or complex numbers with additive identity $\theta$. Then
		
%		(i) $C_{x}$ is a monotone increasing function for all $x\in X\smallsetminus\{\theta\}$.
		
%		(ii) $\theta\not =x_1\leq x_2$ $\implies C_{x_2}(y)\leq C_{x_1}(y)$ for all $y\in X$.
		
%		(iii) $C_{x}(x)=1$ for all $x\in X\smallsetminus\{\theta\}$.
		
%		(iv) If $x\not =\theta$ then $C_{x}(\alpha y)=|\alpha| C_{x}(y)$ for all $\alpha\in\K$ and for all $y\in X$ and hence $C_{x}: X\to [0,\infty)$ is a surjection.
		
%		(v) $C_{\alpha x}(y)$ $=\frac{1}{|\alpha|} C_{x}(y)$ for all $\alpha(\not =0)\in\K$ and for all $x(\not =\theta)$, $y\in X$.
		
%		(vi) $C_{x}$ is an open map for all $x\in X\smallsetminus\{\theta\}$.\label{r:compfuncprop}
%	\end{Res} 

%	\begin{Th}{\em\cite{bal}} Let $X$ be a zero primitive topological evs. Then the following are equivalent:\\
%		{\em(1)} $x$ {\em($\neq \theta$)} is a balanced element of $X$;\\
%		{\em(2)} $C_x(y)\geq 1\Rightarrow x\leq y$\label{Th:Balanced}\end{Th}

%	\begin{Prop}
%		{\em\cite{bal}} In a balanced topological evs, for any two elements
%		$x,y$, \hspace{.02 in} $x\leq y$ $\Leftrightarrow$ $C_z(x)\leq C_z(y)$,
%		$\forall z\neq \theta$.
%		\label{porp:blnc Cx}\end{Prop}
	
	\begin{Prop}{\em\cite{norm}}
		Let $X$ be a zero primitive topological evs over the field $\K$. For any non-zero homogeneous element $x\in X$ and any $y\in X$, $C_x(y)x\leq y$.
		\label{p:leq}\end{Prop} 
	
	Comparing functions provide a mechanism to compare two non-primitive elements on an evs under certain conditions. Its value gives us a degree of measurement of comparability between those elements. Now we shall compute a simple formula for comparing functions on $L^{p}_{+}(\mu)$ and $L^{\infty}_{+}(\mu)$ spaces (see Theorem \ref{t:Lp+comparing} and Theorem \ref{t:L+infty}). Then we shall discuss various types of comparison between functions in these spaces.
	
		\begin{Th}
		Let $f\in L^{p}_{+}(\mu)\smallsetminus\{\theta\}$, where $1\leq p<\infty$. Then the comparing function relative to $f$ is 	\\
		\centerline{$C_{f}(g)=\underset{E\in\mM_f}{\inf} \frac{\|g\|_{p,E}}{\|f\|_{p,E}} \text{ for all } g\in L^{p}_{+}(\mu), \text{ where } \mM_f:=\big\{E\in\mM:\|f\|_{p,E}>0\big\}$.}
		\label{t:Lp+comparing}
	\end{Th} 
	
	\begin{proof}
		Let $f(\not=\theta)\in L^{p}_{+}(\mu)$. Then $\|f\|_{p}\not=0$. This implies $\mX\in\mM_f$ i.e. $\mM_f\not=\emptyset$. Now $\sigma_{f}(g)$ $=\big\{\lambda\in\K:$ $\lambda\cdot f\leq g\big\}$ $=\big\{\lambda\in\K:$ $\|\lambda f\|_{p,E}\leq \|g\|_{p,E}$, $\forall\,  E\in $ $\mM\big\}$ (by Result \ref{r:Lp+rel}) $=\big\{\lambda\in\K:$ $|\lambda| \|f\|_{p,E}$ $\leq\|g\|_{p,E},\, \forall\, E\in\mM\big\}$. 
		
		Define $s:=$ $\underset{E\in\mM_f}{\inf}$ $\frac{\|g\|_{p,E}}{\|f\|_{p,E}}$. Clearly $s\in[0,\infty)$. By definition of $s$, $s\leq$ $\frac{\|g\|_{p,E}}{\|f\|_{p,E}}$, for all $E\in\mM_f$. Therefore $s\|f\|_{p,E}$ $\leq$ $\|g\|_{p,E}$ for all $E\in\mM$. This implies $s\in\sigma_{f}(g)$ and thus $s\leq$ $\underset{\lambda\in\sigma_{f}(g)}{\sup}$ $|\lambda|$ $= C_{f}(g)$.
		
		Let $\lambda\in\sigma_{f}(g)$. Then $\lambda\cdot f\leq g$ which implies $\|\lambda f\|_{p,E}\leq\|g\|_{p,E}$ for all $E\in\mM$ (by Result \ref{r:Lp+rel}). It follows $ |\lambda| \|f\|_{p,E}\leq \|g\|_{p,E}$ for all $E\in\mM$. Thus $ |\lambda|\leq$ $\frac{\|g\|_{p,E}}{\|f\|_{p,E}}$ for all $E\in\mM_f$. So $|\lambda|\leq$ $\underset{E\in\mM_f}{\inf}$ $\frac{\|g\|_{p,E}}{\|f\|_{p,E}}$ $=s$. Hence $\underset{\lambda\in\sigma_{f}(g)}{\sup}$ $|\lambda|$ $\leq$ $s$. Therefore $C_{f}(g)\leq s$.
		
		Consequently, $C_{f}(g)$ $=\underset{E\in\mM_f}{\inf} \frac{\|g\|_{p,E}}{\|f\|_{p,E}}$ for all $g\in L^{p}_{+}(\mu)$.
	\end{proof}
	
	\begin{Th}
        Let $f \in L^{\infty}_{+}(\mu)\smallsetminus\{\theta\}$. Then the comparing function relative to $f$ is given by\\
		\centerline{$C_{f}(g)=\underset{E\in\mM_f}{\inf}\frac{\|g\|_{\infty,E}}{\|f\|_{\infty,E}}$ for all $g\in L^{\infty}_{+}(\mu)$, where $\mM_f:=\big\{E\in\mM:\|f\|_{\infty,E}>0\big\}$.}
		\label{t:L+infty}
	\end{Th}
	
	\begin{proof}
		Proof of this Theorem is similar as that of Theorem \ref{t:Lp+comparing}.	
	\end{proof}
	
   On any measure space $(\mathfrak{X},\mathfrak{M},\mu)$, where $\mu$ is a positive measure, the complex valued $L^{2}$ space of functions possesses a geometric structure induced by the inner product $\langle,\rangle$ defined by $\langle f,g\rangle:=\displaystyle\int_{\mathfrak{X}}f\bar{g}d\mu, \forall\, f,g \in L^{2}(\mu)$. In the following Result, we shall describe the role of orthogonality of two non-zero functions in view of comparing functions with respect to one another on $L^{2}_{+}(\mu)$.

\begin{Res}
	 Let $(\mathfrak{X},\mathfrak{M},\mu)$ be a measure space, where $\mu$ is a positive measure. If two non-zero functions $f,g\in L^{2}_{+}(\mu)$ are orthogonal, then $C_{f}(g)=0=C_{g}(f)$. \label{r:ortho}  
\end{Res}

\begin{proof}
	Let $f,g\in L^{2}_{+}(\mu)\smallsetminus\{\theta\}$ be orthogonal. Then $\langle f,g\rangle=0$. Now by Proposition \ref{p:leq}, $C_{f}(g) f\leq g$, since $L^2_+(\mu)$ is homogeneous (by Theorem \ref{t:Lp+prop}). So $C_{f}(g) f^2\leq fg$. Therefore by Result \ref{r:Lp+rel}, it follows that $\displaystyle\int_{\mathfrak X} C_{f}(g) f^2 d\mu\leq \int_{\mathfrak X} fg d\mu=\langle f,g\rangle=0$. Therefore $C_{f}(g)=0$ (since $f\neq\theta$). Similarly $C_{g}(f)=0$. 
\end{proof}

However converse of this may not be true as the following example shows.

\begin{Ex}
	Let $\mathfrak{X}=[0,\frac{\pi}{2}]$, $\mathfrak{M}$ be the $\sigma$-algebra of all Lebesgue measurable sets in $[0,\frac{\pi}{2}]$ and $m$ be the Lebesgue measure. Let $f(x):=\sqrt{\sin x},\ x\in[0,\frac{\pi}{2}]$ and $g(x):=\sqrt{\cos x}$, $x\in[0,\frac{\pi}{2}]$. Then $f,g\in L^{2}_{+}([0,\frac{\pi}{2}])\smallsetminus\{\theta\}$. Now $C_{f}(g)=\underset{E\in\mM_f}{\inf} \frac{\|g\|_{2,E}}{\|f\|_{2,E}}$ \big[$\mM_f:=\{E\in\mM:\|f\|_{2,E}>0\}$\big] = $\underset{E\in\mM_f}{\inf} \frac{\sqrt{\int_E\cos x\,dm}}{\sqrt{\int_E\sin x\,dm}}=\displaystyle\lim_{\epsilon\to\frac{\pi}{2}^-}\tfrac{\sqrt{\int_\epsilon^\frac{\pi}{2}\cos x\,dm}}{\sqrt{\int_\epsilon^\frac{\pi}{2}\sin x\,dm}}=\lim_{\epsilon\to\frac{\pi}{2}^-}\sqrt{\tfrac{1-\sin\epsilon}{\cos\epsilon}}=0$. Simailarly, $C_g(f)=\displaystyle\lim_{\epsilon\to0^+}\tfrac{\sqrt{\int_0^\epsilon\sin x\,dm}}{\sqrt{\int_0^\epsilon\cos x\,dm}}=\lim_{\epsilon\to0^+}\sqrt{\tfrac{1-\cos\epsilon}{\sin\epsilon}}=0$. Now $\int_{0}^\frac{\pi}{2}\sqrt{\sin x\cos x}\,dm>0$ which implies that $f,g$ are not orthogonal.\qed
\label{e:L2+}\end{Ex}

We can generalize the Result \ref{r:ortho} on $L^{p}_{+}(\mu)$ spaces for $1\leq p\leq\infty$. For this we need the following definition.

\begin{Def}
	On any non-empty set $Z$ without any topological structure, \textit{support} of a function $f:Z\to\R$, denoted as $\Delta(f)$, is defined by $\Delta(f):=\{x\in Z:f(x)\not=0\}$. If $Z$ is a topological space, then \textit{support} of $f$ on $Z$ is defined as $\Delta(f):=\overline{\{x\in Z:f(x)\not=0\}}$.
\end{Def}

It is easy to check that for any set $Z$ without a topological structure and two functions $f,g:Z\to\R$, $\Delta(fg)=\{x\in Z:f(x)g(x)\neq0\}=\Delta(f)\cap\Delta(g)$. Thus two functions $f,g\in L^2_+(\mu)\smallsetminus\{\theta\}$ will be orthogonal iff $\displaystyle\int_{\mathfrak{X}}fgd\mu=0$ iff $fg=0\ \mu$-almost everywhere [since $f,g\geq0$] iff $\mu(\Delta(fg))=0$ iff $\mu(\Delta(f)\cap \Delta(g))=0$. Using this we can establish the following generalization of the Result \ref{r:ortho}.

\begin{Th}
	Let $(\mathfrak{X},\mathfrak{M},\mu)$ be a measure space, where $\mu$ is a positive measure. Let $f,g\in L^{p}_{+}(\mu)\smallsetminus\{\theta\}$, $1\leq p\leq\infty$, such that $\mu\big(\Delta(f)\cap\Delta(g)\big)=0$. Then $C_{f}(g)=0=C_{g}(f)$.\label{t:supp}
\end{Th}

\begin{proof}
	\textbf{Case-1:} First we consider $1\leq p<\infty$. From Theorem \ref{t:Lp+comparing}, it follows that $C_{f}(g)= \underset{E\in\mM_f}{\inf} \frac{\|g\|_{p,E}}{\|f\|_{p,E}}$, where $\mathfrak{M}_f:=\big\{E\in\mM:\|f\|_{p,E}>0\big\}$.\\	
	Since $f\neq\theta$, $\mu(\Delta(f))>0$ and hence $\Delta(f)\in\mathfrak{M}_f$. So $\big(\|g\|_{p,\Delta(f)}\big)^{p}=\displaystyle\int_{\Delta(f)} |g|^p d\mu = \displaystyle\int_{\Delta(g)\cap \Delta(f)}|g|^{p}d\mu=0$, since $\mu\big(\Delta(f)\cap \Delta(g)\big)=0$. Consequently $C_{f}(g)\leq \frac{\|g\|_{p,\Delta(f)}}{\|f\|_{p,\Delta(f)}}=0$. Simillarly, we can show that $C_{g}(f)=0$.\\	
	\textbf{Case-2:} Now we consider $p=\infty$. From Theorem \ref{t:L+infty}, it follows that $C_{f}(g)=\underset{E\in\mM_f}{\inf}\frac{\|g\|_{\infty,E}}{\|f\|_{\infty,E}}$, where $\mM_f:=\big\{E\in\mM:\|f\|_{\infty,E}>0\big\}$.\\	
	Since $f\neq\theta$, $\mu(\Delta(f))>0$ and hence $\Delta(f)\in\mathfrak{M}_f$. Since $\mu\big(\Delta(f)\cap\Delta(g)\big)=0$, we can say that for any $\alpha>0$, $g(x)\leq \alpha$ for $\mu$-almost all $x\in\Delta(f)$. It then follows that $\|g\|_{\infty,\Delta(f)}=0$. Hence $C_{f}(g)\leq\frac{\|g\|_{\infty,\Delta(f)}}{\|f\|_{\infty,\Delta(f)}}=0 $. Similarly, we can obtain that $C_{g}(f)=0$.   
\end{proof}

\begin{Rem}
	For any two non-zero functions $f,g\in L^{p}_{+}(\mu)$, if atleast one of $C_{f}(g)$ and $C_{g}(f)$ is non-zero, then $\mu\big(\Delta(f)\cap\Delta(g)\big)>0$ and hence $\Delta(f)\cap\Delta(g)\not=\emptyset$ (by Theorem \ref{t:supp}).  
\end{Rem}

Converse of Theorem \ref{t:supp} is not true in general as the following example shows. 
	
\begin{Ex}
	Let $(\R,\mathfrak{M},m)$ be the Lebesgue measure space and $f(x):=x\chi_{_{[0,2]}}(x)$, $g(x):=x\chi_{_{[1,3]}}(x)$. Then $f,g\in L^p_+(m)$. Define $\mathfrak{M}_f:=\big\{E\in\mathfrak{M}: \|f\|_{p,E}>0\big\}=\big\{E\in\mathfrak{M}: E\subseteq[0,2]\text{ and }m(E)>0\big\}$. Then $C_{f}(g)=\underset{E\in\mathfrak{M}_f}{\inf} \frac{\|g\|_{p,E}}{\|f\|_{p,E}} \leq \frac{\|g\|_{p,[0,1)}}{\|f\|_{p,[0,1)}}= 0$. Simillarly, we can show that $C_{g}(f)=0$. Now $m(\Delta(f)\cap\Delta(g))=m([1,2])=1>0$.\qed
\end{Ex}	
	
We now introduce the following concepts which explore another mode of comparison between two measurable functions.

\begin{Def}
	Let $(\mX,\mM,\mu)$ be a measure space. Two measurable functions $f,g:\mX\to\R$ are said to be \textit{orthogonal} or \textit{singular}, written as $f\perp g$, if $\mu\big(\Delta(f)\cap\Delta(g)\big)=0$, where $\Delta(f):=\{x\in\mX:f(x)\neq0\}$ is the support of $f$.
\end{Def}

\begin{Def}
	Let $(\mX,\mM,\mu)$ be a measure space. For any $\mathcal{S}\subseteq L^p_+(\mu)$, $1\leq p\leq\infty$, the \textit{orthogonal complement} $\mathcal S^\perp$ of $\mathcal{S}$ is defined as\\ \centerline{$\mathcal S^\perp:=\big\{f\in L^p_+(\mu):f\perp g,\forall\,g\in\mathcal{S}\big\}$}
\end{Def}

\begin{Th}
	For any $\mathcal{S}\subseteq L^p_+(\mu)$, $1\leq p\leq\infty$, $\mathcal S^\perp$ is a subevs of $L^p_+(\mu)$.
\label{t:Lp+sub}\end{Th}

\begin{proof}
	Since $\Delta(\theta)=\emptyset$ it follows that for any $g\in\mathcal{S}$, $\mu(\Delta(\theta)\cap\Delta (g))=\mu(\emptyset)=0$ and hence $\theta\in\mathcal{S^\perp}$.
	
	For any $f\in\mathcal{S^\perp}$ and any $\alpha\in\K\smallsetminus\{0\}$ we have $\Delta(\alpha f)=\{x\in\mX:|\alpha|f(x)\neq0\}=\Delta(f)$. Also if $\alpha=0$ then $\Delta(\alpha f)=\emptyset$. Thus for any $g\in\mathcal{S}$ and any $\alpha\in\K\smallsetminus\{0\}$ we have $\mu(\Delta(\alpha f)\cap\Delta(g))=\mu(\Delta(f)\cap\Delta(g))=0$. Again for $\alpha=0$ we have $\mu(\Delta(\alpha f)\cap\Delta(g))=\mu(\emptyset)=0$. Thus $\alpha f\in\mathcal{S^\perp}$ for any $\alpha\in\K$.
	
	Let $f,f'\in\mathcal{S^\perp}$. Then $\Delta(f+f')=\{x\in\mX:f(x)+f'(x)\neq0\}=\{x\in\mX:f(x)\neq0\}$ $\cup\{x\in\mX:f'(x)\neq0\}=\Delta(f)\cup\Delta(f')$. Therefore $\mu\big(\Delta(f+f')\cap\Delta(g)\big)\leq\mu\big(\Delta(f)\cap\Delta(g)\big)+\mu\big(\Delta(f')\cap\Delta(g)\big)=0$. This justifies that $f+f'\in\mathcal{S^\perp}$.
	
	Clearly $[\mathcal{S^\perp}]_0=\{\theta\}$, since for any $f\in \mathcal{S^\perp}\smallsetminus\{\theta\}$, $\frac{1}{2}f\leq f$ and $\frac{1}{2}f\in\mathcal{S^\perp}$. Thus $[\mathcal{S^\perp}]_0=\{\theta\}=[L^p_+(\mu)]_0\cap\mathcal{S^\perp}$.
	
	Also for any $f\in\mathcal{S^\perp}$, $f\geq\theta$ where $\theta\in[\mathcal{S^\perp}]_0$.
	
	Thus in view of the Note \ref{n:subevs}, $\mathcal{S^\perp}$ is a subevs of $L^p_+(\mu)$, $1\leq p\leq\infty$.
\end{proof}

\begin{Th}
	Let $\mathcal{M}$ be a subevs of $L^p_+(\mu)$, $1\leq p\leq\infty$ such that for any $f\in L^p_+(\mu)$, $f\chi_{_{M}}\in\mathcal{M}$ where $M:=\bigcup\big\{\Delta(g)\cap\Delta(f):g\in\mathcal{M}\big\}$. Then $L^p_+(\mu)=\mathcal{M}\oplus\mathcal{M^\perp}$.
\label{t:oplus}\end{Th}

\begin{proof}
	Clearly $\mathcal{M+M^\perp}\subseteq L^p_+(\mu)$ by Theorem \ref{t:Lp+sub}. If $f\in\mathcal{M\cap M^\perp}$ then $\mu(\Delta(f))=0$ which implies $f=\theta\ \mu$-almost everywhere. Thus $\mathcal{M}\oplus\mathcal{M^\perp}\subseteq L^p_+(\mu)$.
	
	To prove the reverse inclusion let $f\in L^p_+(\mu)$, $M:=\bigcup\big\{\Delta(g)\cap\Delta(f):g\in\mathcal{M}\big\}$ and $B:=\Delta(f)\smallsetminus M$. By hypothesis $f\chi_{_{M}}\in\mathcal{M}$ which implies that $f\chi_{_{M}}$ is a $p$-integrable function and hence $M\in\mathfrak{M}$. Then $B\in\mathfrak{M}$. Define $h:=f\chi_{_{B}}$. Then $h\geq0$ and $\displaystyle\int_{\mX}h^pd\mu=\int_{B}f^pd\mu\leq\int_{\mX}f^pd\mu<\infty$ if $1\leq p<\infty$. If $p=\infty$, $\|h\|_{\infty}=\|f\|_{\infty,B}\leq\|f\|_{\infty}<\infty$. Thus $h\in L^p_+(\mu)$ for $1\leq p\leq\infty$. Now $\Delta(h)\cap\Delta(g)=B\cap\Delta(g)=\emptyset$ for any $g\in\mathcal{M}$. So $\mu(\Delta(h)\cap\Delta(g))=0$ for any $g\in\mathcal{M}$. Thus $h\perp g$ for any $g\in\mathcal{M}$. In other words $h\in\mathcal{M^\perp}$.
	
	Define $\varphi=f\chi_{_{M}}$. By hypothesis, $\varphi\in\mathcal{M}$. Since $\Delta(f)=B\cup M$ and $B\cap M=\emptyset$ it follows that $f=\varphi+h\in\mathcal{M+M^\perp}$.
	
	This completes the proof.
\end{proof}

For any $f\in L^p_+(\mu)$, $1\leq p<\infty$, $\mu_f(E):=\displaystyle\int_{E}f^pd\mu$ for $E\in\mM$ defines a finite positive measure on the measurable space $(\mX,\mM$). Now we can have the following characterisation of the orthogonality between two functions in $L^p_+(\mu)$.

\begin{Th}
	Two functions $f,g\in L^p_+(\mu)$, $1\leq p<\infty$ are orthogonal iff $\mu_f,\mu_g$ are singular.
\end{Th}

\begin{proof}
	Let $f,g\in L^p_+(\mu)$ such that $f\perp g$. Then $\mu\big(\Delta(f)\cap\Delta(g)\big)=0$. So for any $E\in\mM$, $\mu_f(E)=\displaystyle\int_{E}f^pd\mu=\int_{E\cap\Delta(f)}f^pd\mu=\int_{E\cap A}f^pd\mu=\mu_f(E\cap A)$ where $A:=\Delta(f)\smallsetminus\Delta(f)\cap\Delta(g)$ i.e. $\mu_f$ is concentrated on $A\in\mM$. Similarly, $\mu_g(E)=\displaystyle\int_{E\cap\Delta(g)}g^pd\mu=\int_{E\cap B}g^pd\mu=\mu_g(E\cap B)$ where $B:=\Delta(g)\smallsetminus\Delta(f)\cap\Delta(g)\in\mM$. i.e. $\mu_g$ is concentrated on $B\in\mM$. Clearly $A\cap B=\emptyset$. This justifies that $\mu_f,\mu_g$ are singular.
	
	Conversely let $\mu_f,\mu_g$ be singular. Then there exists $A,B\in\mM$ with $A\cap B=\emptyset$ such that $\mu_f,\mu_g$ are concentrated on $A,B$ respectively. So $\mu_f(\mX)=\mu_f(A)$ which implies $\displaystyle\int_{\mX}f^pd\mu=\int_{A}f^pd\mu$ which again implies $\Delta(f)\subseteq A$ [since $f\geq0$]. Similarly, $\mu_g(\mX)=\mu_g(B)$ implies $\Delta(g)\subseteq B$ [since $g\geq0$]. Therefore $\Delta(f)\cap\Delta(g)=\emptyset$ and hence $\mu\big(\Delta(f)\cap\Delta(g)\big)=0$. Thus $f\perp g$.
\end{proof}

In the remaining part of this paper, we shall present another mode of comparison between measurable functions. Let us start with the following concept.

\begin{Def}
	Let $(\mX,\mM,\mu)$ be a measure space. Two measurable functions $f,g:\mX\to[0,\infty)$ are said to be \textit{comparable} if there is an $\alpha>0$ such that either $\alpha f(x)\leq g(x)$ for almost all $x\in\mX$ or $\alpha g(x)\leq f(x)$ for almost all $x\in\mX$.
\end{Def}

\begin{Th}
	Let $f,g\in L^{p}_{+}(\mu)\smallsetminus\{\theta\}$, $1\leq p\leq\infty$. Then $C_f(g)>0$ if and only if there exists $\alpha>0$ such that $\alpha f\leq g$. Moreover in that case $C_{f}(g) f \leq g$.
	\label{t:iff}
\end{Th}

\begin{proof}
	\textbf{Case-1:} First consider $1\leq p <\infty$. Suppose that $C_{f}(g)>0$. Since $L^{p}_{+}(\mu)$ is a homogeneous evs and $f$ is a non-zero function on $\mathfrak{X}$, we can conclude $C_{f}(g) f \leq g$ (by Proposition \ref{p:leq}), where $C_{f}(g)>0$.
	
	Let there exists $\alpha > 0$ such that $\alpha f \leq g$. Therefore $\| \alpha f \|_{p,E}\leq \|g\|_{p,E}$, for all $E \in \mathfrak{M}$ (by Result \ref{r:Lp+rel}). Consequently, $\alpha \leq \frac{\|g\|_{p,E}}{\|f\|_{p,E}}$, for all $E\in \mathfrak{M}_f$. Hence $C_{f}(g)\geq \alpha>0$ (by Theorem \ref{t:Lp+comparing}). 
	
	\textbf{Case-2:} Let $p=\infty$. Proof is similar as Case-1 and using Theorem \ref{t:L+infty}.
\end{proof}

\begin{Rem}
	From Theorem \ref{t:iff} we can say, for any two functions $f,g \in L^{p}_{+}(\mu)\smallsetminus\{\theta\}$, $1\leq p\leq\infty$, $C_{f}(g)=0$ if and only if there does not exist any $\alpha >0$ such that $\alpha f\leq g$. In other words, $f,g$ are comparable iff either $C_f(g)>0$ or $C_g(f)>0$.
	\label{r:not compare}
\end{Rem}

\begin{Cor}
	For any two functions $f,g \in L^{p}_{+}(\mu)\smallsetminus\{\theta\}$, $1\leq p\leq\infty$, $C_{f}(g)C_{g}(f)>0$ if and only if there exists $\alpha, \beta >0$ such that $\alpha f \leq g \leq \beta f$. Moreover in that case $C_{f}(g) f \leq g\leq C_g(f)^{-1} f$.
	\label{t:funcompare}
\end{Cor}

\begin{proof}
	The proof follows from the proof of Theorem \ref{t:iff}.
\end{proof}

\noindent\textbf{\underline{Conclusion} :} Using Theorem \ref{t:iff} we can compare two non-negative measurable ($p$-integrable or essentially bounded) functions.\\ For example, Let $\mathfrak{X}=[0,\frac{\pi}{2}]$, $\mathfrak{M}$ be the $\sigma$-algebra of all Lebesgue measurable sets in $[0,\frac{\pi}{2}]$ and $m$ be the Lebesgue measure. Let $f(x):=\sqrt[p]{\sin x},\ x\in[0,\frac{\pi}{2}]$ and $g(x):=\sqrt[p]{\cos x}$, $x\in[0,\frac{\pi}{2}]$. Then $f,g\in L^{p}_{+}([0,\frac{\pi}{2}])\smallsetminus\{\theta\}$, for $1\leq p<\infty$. Now by similar arguments as in Example \ref{e:L2+}, we have $C_f(g)=0=C_g(f)$. Thus by Theorem \ref{t:iff}, $\sqrt[p]{\sin x}$ and $\sqrt[p]{\cos x}$, $x\in[0,\frac{\pi}{2}]$ are not comparable.

We conclude this article by posing some new problems in this context.\\
(1) It is interesting to explore the concept of orthogonal basis of $L^p_+(\mu)$ for $1\leq p\leq\infty$ using the concept of orthogonality introduced here.\\
(2) Is the orthogonal complement $\mathcal{S^\perp}$ of a set $\mathcal{S}\subseteq L^p_+(\mu)$ a closed subevs ?

\noindent\textbf{\underline{Disclosure statement} :} The authors report that there are no competing interests
to declare.

	\end{document}